\documentclass[a4paper,12pt]{article}
\usepackage{amsmath,amssymb,amsthm,graphics,latexsym,amsfonts}
\usepackage{fancyhdr}
\usepackage{graphics}
\usepackage{booktabs,amssymb}

\title{\Large Subcubic spanning trees with a prescribed set of odd-degree vertices
\thanks{The work was supported by the Youth Fund Project of Lanzhou Jiaotong University (No. 1200061328), NSFC (No. 12661072, No. 12601667)}}
\author{ {Tao Wang}\\
\small  Institute of Applied Mathematics, Lanzhou Jiaotong
University \\ \small  Lanzhou, Gansu 730070, P.R.China \\
{Baoyindureng Wu \footnote{Corresponding author.
Email: baoywu@163.com (B. Wu) }}\\
\small College of Mathematics and System Sciences, Xinjiang
University \\ \small  Urumqi, Xinjiang 830046, P.R.China  \\}
\date{}

\newtheorem{theorem}{Theorem}[section]
\newtheorem{lemma}[theorem]{Lemma}

\newtheorem{proposition}[theorem]{Proposition}

\newtheorem{question}[theorem]{Question}

\newcommand{\parthead}[1]{\par\smallskip\noindent\textit{#1.}\enspace}

\newcommand{\doi}[1]{\href{https://doi.org/#1}{doi:\nolinkurl{#1}}}
\usepackage{indentfirst}

\begin{document}
\maketitle

{\small \noindent{\bfseries Abstract} Let $G$ be a graph of order $n$ with minimum degree at least $(n+1)/2$.
We prove that for every nonempty set $S\subseteq V(G)$ of even cardinality, $G$ has a spanning tree $T$ in which each vertex of $S$ has degree one or three
and every other vertex has degree two. This proves the nonempty cases of Conjectures 2.3 and 2.4 of Liu and Wu, with the additional bound $\Delta(T)\le3$ on the maximum degree. The minimum degree threshold is sharp for every even $|S|$ with $0<|S|<n$. We also give an $O(n^4)$-time construction under a weaker degree-sum hypothesis. The proof uses two choices of a root to control the neighborhoods of omitted vertices and then counts the vertices of degree three that can be replaced by any omitted vertex.

\section {\large Introduction}
For a graph $H$, let $O(H)$ denote the set of vertices of odd degree in $H$.
All graphs in this paper are finite, simple and undirected. If $G$ is
connected and $S\subseteq V(G)$ has even cardinality, one can pair the
vertices of $S$, join each pair by a path and take the symmetric difference
of the path edge sets. The resulting spanning subgraph $H$ satisfies
$O(H)=S$. Gutin and Yeo~\cite{GY} showed that one can choose
$H$ to be a forest whose components are induced subgraphs of $G$.

Requiring a single tree changes the problem even for $|S|=2$. A nontrivial
tree with just two vertices of odd degree has exactly two leaves and hence
is a path. Thus prescribing these two vertices amounts to prescribing the
ends of a Hamilton path. At the other extreme, when $S=V(G)$, we seek an
\emph{odd spanning tree}. Every such tree is homeomorphically irreducible,
that is, it has no vertex of degree two. Albertson, Berman, Hutchinson and
Thomassen~\cite{ABHT} studied the existence of homeomorphically irreducible
spanning trees. Zheng and Wu~\cite{ZW} proved that every graph of even
order $n$ and minimum degree at least $n/2+1$ has an odd spanning tree.

Liu and Wu~\cite{LW} studied the possible values of $|O(T)|$ as $T$
ranges over the spanning trees of a graph $G$ of order $n\ge2$. They
showed that if $\delta(G)\ge(n+1)/2$, then each even integer between
$2$ and $n$ occurs. In
Conjecture~2.3 they asked whether one can prescribe the set $O(T)$ itself.
Conjecture~2.4 asks in addition that every vertex outside this set have
degree two. In both questions the empty set must be excluded, since every
tree of order at least two has at least two leaves.

A graph of maximum degree at most three is \emph{subcubic}. We prove that
a subcubic tree suffices for both conjectures.

\begin{theorem}\label{thm:main}
Let $G$ be a graph of order $n\ge2$ with $\delta(G)\ge(n+1)/2$.
For every nonempty set $S\subseteq V(G)$ of even cardinality there is a
spanning tree $T$ of $G$ satisfying
\begin{equation}
 d_T(v)\in\{1,3\}\quad(v\in S),\qquad
 d_T(v)=2\quad(v\in V(G)\setminus S). \tag{T}\label{eq:T}
\end{equation}
\end{theorem}

If $|S|=2k$, the degree sum of $T$ gives exactly $k+1$ leaves and $k-1$
vertices of degree three. In particular, for $k\ge2$ the bound on the maximum degree is best possible, since a path has only two odd-degree vertices. For $k=1$ the theorem gives the minimum degree case of
Ore's Hamilton-connectedness theorem~\cite{Ore}. For $S=V(G)$ it gives a
subcubic odd spanning tree under the degree bound of Zheng and Wu.

We will prove the following more general result. The degree sum is required
on all nonedges and also on the edges of $G[S]$.

\begin{theorem}\label{thm:sum}
Let $G$ be a graph of order $n\ge2$, and let $S\subseteq V(G)$ be nonempty
and of even cardinality. Suppose that for distinct vertices $x,y$,
\begin{equation}
 d_G(x)+d_G(y)\ge n+1
 \quad\text{whenever }xy\notin E(G)\text{ or }\{x,y\}\subseteq S. \tag{D}\label{eq:D}
\end{equation}
Then a spanning tree satisfying \eqref{eq:T} can be found in $O(n^4)$ time.
\end{theorem}

For example, add a vertex with exactly three neighbors to $K_{n-1}$, where
$n\ge6$. The resulting graph satisfies \eqref{eq:D} for every choice of
$S$, although its minimum degree is $3<(n+1)/2$.

Write $W=V(G)\setminus S$. We call a tree $T\subseteq G$ \emph{admissible} if
it has at least two vertices, contains $W$, and satisfies the degree
requirements in \eqref{eq:T} at every vertex it contains. In particular,
only vertices of $S$ may be omitted. Starting with a path cover of $G[W]$,
we construct an admissible tree in Section~\ref{sec:start}. In
Section~\ref{sec:extend} we show how to enlarge this tree or reduce the
number of edges induced by the omitted vertices. The difficulty is that
attaching two leaves at a vertex of $W$ would give it degree four. We
instead exchange edges and replace vertices of degree three, preserving
the degrees on $W$ throughout.

\section{Constructing an admissible tree}\label{sec:start}

Throughout the proof of Theorem~\ref{thm:sum} we assume \eqref{eq:D} and
write $s=|S|=2k$ and $w=|W|$. For $X\subseteq V(G)$, put
$d_X(v)=|N_G(v)\cap X|$. For a tree $U\subseteq G$, write
$R_U=V(G)\setminus V(U)$ and, for $z\in R_U$, put
\[
 b_U(z)=\sum_{v\in N_G(z)\cap V(U)}(2-d_U(v)).
\]
For two trees $U,U'$ put $\mathcal{D}(U,U')=|E(U)\mathbin{\triangle} E(U')|$.

\begin{lemma}\label{lem:insert}
Let $U$ be a tree in $G$, let $p\in V(U)$ and let $z\in R_U$. Write
$R=R_U$ and $r=|R|$. If $pz\in E(G)$ or
\begin{equation}\label{eq:insert}
 d_R(p)+d_R(z)+b_U(z)<r+2,
\end{equation}
then there is a tree $U'$ on $V(U)\cup\{z\}$ in which $z$ is a leaf,
the degree of $p$ increases by one and the degrees of all other
vertices of $U$ are unchanged. Moreover, $\mathcal{D}(U,U')\le3$.
\end{lemma}

\begin{proof}
If $pz\in E(G)$, add $pz$. Otherwise root $U$ at $p$. If some parent
$v$ and child $u$ satisfy $vz,pu\in E(G)$, delete $vu$, reconnect the
subtree at $u$ by $pu$, and add $vz$. Since $v\ne p$, the edge $pu$
was not in $U$.

If no such edge exists, the vertices in $N_G(p)\cap V(U)$ are disjoint from
the set of all children of vertices in $N_G(z)\cap V(U)$. Neither set
contains $p$. Each $v\in N_G(z)\cap V(U)$ has precisely $d_U(v)-1$ children. Hence
\[
 d_G(p)-d_R(p)+d_G(z)-d_R(z)-b_U(z)\le n-r-1.
\]
As $pz$ is a nonedge, \eqref{eq:D} contradicts \eqref{eq:insert}.
\end{proof}

\subsection{A path cover and its ends}
A path cover here consists of vertex-disjoint paths covering the given
vertex set. We allow single vertices as paths. Write $A(u)=N_G(u)\cap S$
for $u\in W$.

\begin{lemma}\label{lem:cover}
There is a path cover of $G[W]$ with $t$ paths such that any two ends $u,v$
of distinct paths satisfy
\begin{equation}\label{eq:ends}
 d_W(u)+d_W(v)\le w-t,\qquad |A(u)|+|A(v)|\ge s+t+1.
\end{equation}
Such a cover can be found in $O(n^4)$ time.
\end{lemma}

\begin{proof}
Start with singleton paths. For each ordered pair $u,v$ of ends
of distinct paths, try the following changes. After any successful
change, restart the search with the smaller cover.

If $uv$ is an edge, concatenate the paths. Otherwise, write the path
containing $u$ as $u=u_1,\ldots,u_a$. If $uu_{i+1}$ and $vu_i$ are edges
for some $1<i<a$, delete $u_i u_{i+1}$ and add these two edges to join
the paths into one. Finally, on any third path $z_1,\ldots,z_b$, if
$uz_i$ and $vz_{i+1}$ are edges for some $1\le i<b$, delete $z_i z_{i+1}$
and add these two edges to turn three paths into two.

With an adjacency matrix, checking all paths for one pair takes $O(n)$
time. There are $O(n^2)$ pairs per search and at most $n$ searches.
On termination, $uv$ and $vu_a$ are absent and for each $1\le i<a$
at most one of $uu_{i+1},vu_i$ is present. Thus $u,v$ have at most
$a-1$ neighbors in total on the path of $u$, counting common neighbors
twice. The same argument applies on the path of $v$. On a third path
$uz_b,vz_1$ are absent and at most one of $uz_i,vz_{i+1}$ is present for
each $i<b$, giving at most $b-1$ neighbors in total. Summing proves the
first inequality. The second follows from \eqref{eq:D} on the nonedge $uv$.
\end{proof}

When $t\ge2$, \eqref{eq:ends} gives the following bounds for ends on distinct paths.
\begin{equation}\label{eq:lists}
 t\le s-1,\qquad |A(u)|\ge t+1,\qquad |A(u)\cap A(v)|\ge t+1.
\end{equation}

\begin{lemma}\label{lem:one}
If $W$ is empty or $G[W]$ has a Hamilton path, then $G$ has an admissible
path. Given the Hamilton path when $W\ne\varnothing$, the construction
takes $O(n^4)$ time.
\end{lemma}

\begin{proof}
The hypotheses of Theorem~\ref{thm:sum} exclude $n=2$. Every vertex has
degree at least two, since a vertex with a nonneighbor has degree at
least three by \eqref{eq:D}. The cases $w=0,1$ follow by taking an edge
or a path of length two through the unique vertex of $W$.

Suppose $w\ge2$. There are two disjoint edges $ax,by$ with $a,b\in S$
and $x,y\in W$. Indeed, deleting any vertex leaves a connected graph,
since vertices in two different components after such a deletion would
have degree sum at most $n-1$ in $G$. If there were no two disjoint
edges across the cut, all edges of the cut would have a common end,
contradicting this connectivity as both sides have order at least two.
For $w=2$ use $axyb$.

Let $w\ge3$. Recall that a Hamilton path $v_1\cdots v_m$ in a graph $H$ of
order $m\ge3$ can be closed to a Hamilton cycle if its ends are adjacent
or their degrees sum to at least $m$. In the latter case some $i<m$
satisfies $v_1v_{i+1},v_iv_m\in E(H)$, by counting the $m-1$ possible indices. These edges give the cycle $v_1\cdots v_i v_m v_{m-1}\cdots v_{i+1}v_1$ when the ends are nonadjacent.

If the ends $u,v$ of the given path in $G[W]$ can be joined to distinct
vertices of $S$, we are done. Otherwise one of $A(u),A(v)$ is empty or
both are the same singleton. Thus $|A(u)|+|A(v)|\le s$. If $uv$ is a
nonedge, \eqref{eq:D} gives $d_W(u)+d_W(v)\ge w+1$. In either case we
obtain a Hamilton cycle of $G[W]$.

Orient this cycle and denote successors by a superscript $+$. If two
consecutive vertices have distinct representatives in their respective
$A$-sets, delete the edge between them and attach the representatives.
Otherwise $x,y$ are not consecutive, $A(x^+)\subseteq\{a\}$ and
$A(y^+)\subseteq\{b\}$. Add an auxiliary vertex $q$ adjacent only to
$x,y$. Replace $xx^+,yy^+$ on the cycle by $xq,qy$ to obtain a Hamilton
path with ends $x^+,y^+$. If these ends are nonadjacent, their degree
sum in the auxiliary graph is at least $n+1-2\ge w+1$ by \eqref{eq:D}.
Thus the path can again be closed to a Hamilton cycle. Deleting $q$
gives a Hamilton path from $x$ to $y$ in $G[W]$, which we extend to a path from $a$ to $b$. Testing pairs of edges between $S$ and $W$ for disjointness takes $O(n^4)$ time by direct enumeration. The remaining searches take $O(n^2)$ time.
\end{proof}

\subsection{Joining the paths}

\begin{proposition}\label{prop:start}
An admissible tree can be constructed in $O(n^4)$ time.
\end{proposition}

\begin{proof}
Take the cover from Lemma~\ref{lem:cover}. By Lemma~\ref{lem:one} we may
assume $t\ge2$. Initially mark both ends of each path, marking a singleton
twice. A mark at $u$ represents one edge still needed at $u$ to give it
degree two. Each time we join a marked end to a new vertex of $S$, we
erase one mark there.

\parthead{Joining three components at a time}
Whenever three marked ends from different components have a common
unused neighbor in $S$, we may join all three to this neighbor. This
merges three components into a tree and gives the new vertex degree three.
Every component retains at least two marks, since a merger leaves at
least $3\cdot2-3=3$ marks in the new component.

After $j$ mergers there are $t-2j$ components. If at least four remain,
choose one marked end from each of four components. Their original
paths are distinct. By \eqref{eq:ends} the four sets $A(u)$ have total
size at least $2(s+t+1)$. If every unused vertex of $S$ belonged to
at most two of the sets, their total size would be at most
\[
 4j+2(s-j)=2s+2j<2(s+t+1).
\]
Hence we may continue until two or three components remain.

If three components remain and another merger is possible, perform it.
We now have a tree. Attach a different unused vertex of $S$ as a leaf
at each remaining mark. With $j=(t-1)/2$ mergers, the total number of
vertices of $S$ required is $j+2t-3j=t+1$. Thus \eqref{eq:lists}
allows us to choose the leaves greedily.

Suppose instead that there are three components and no further merger
is possible. Then $j=(t-3)/2$. For any choice of one marked end from
each component, summing \eqref{eq:ends} over the three pairs gives a lower bound of $\tfrac32(s+t+1)$ on the sum
of the sizes of the three sets $A(u)$. Each vertex outside their common
intersection contributes at most two to this sum. The intersection
therefore has size at least
\[
 \tfrac32(s+t+1)-2s=\tfrac12(3t+3-2k).
\]
If $t\ge k-2$, this exceeds $j$, a contradiction. Moreover, if one
marked end had $|A(u)|=t+1$, every marked end in the other two components
would be adjacent to all of $S$ by \eqref{eq:ends}. Since $t+1>j$, a merger would again be possible. Thus in this case
\begin{equation}\label{eq:three}
 t\le k-3,\qquad |A(u)|\ge t+2\quad\text{for every remaining mark at }u.
\end{equation}

\parthead{Joining pairs of ends}
For two remaining components, choose one mark in each and pair them.
For three remaining components, choose two marks in one component and
pair them with one mark from each of the other two components. Let $h$
be the number of pairs. Then
\[
 h\in\{1,2\},\qquad 2j+h=t-1.
\]
Let $B_i$ be the common neighborhood in $S$ of the ends in pair $i$.
By \eqref{eq:lists}, $|B_i|\ge t+1$. For each pair we will join its ends
to a new vertex of $B_i$, called its connector. These connections unite
the components into a tree. Each connector will need one additional edge.

Let $D$ initially consist of the $j$ vertices of $S$ already used.
While there is an unprocessed pair $i$ and an edge $px$ of $G[S\setminus D]$
with $p\in B_i$, use $p$ as its connector, attach $x$ to $p$ as a leaf,
and add $p,x$ to $D$. Let $\ell$ be the number of pairs processed in
this way. Fix $D$ at this point. For every remaining pair $i$, each
vertex of $B_i\setminus D$ is isolated in $G[S\setminus D]$. Choose distinct
connectors in these sets for the remaining pairs. This is possible since
the total number of vertices of $S$ used so far, including the connectors,
is $j+h+\ell$, at most $t$ if $h=1$ and at most $t+1$ if $h=2$.

\parthead{Attaching the remaining leaves}
Attach a fresh vertex of $S$ to each remaining mark. The total number
of vertices of $S$ needed by the end of this step is
\begin{equation}\label{eq:used}
 j+h+\ell+(2t-3j-2h)=t+1+\ell.
\end{equation}
The remaining marks come from distinct original paths, since every
original path has participated in at least one connection. We process these marks in order of increasing set size, breaking ties arbitrarily.

If $h=1$, then $t$ is even, so $t\le s-2$ by \eqref{eq:lists}.
At most one of the remaining sets has size $t+1$, since
$2(t+1)<s+t+1$. The first choice is possible as at most $t$ vertices
have been used, and every subsequent set has size at least $t+2$.
If $h=2$, use \eqref{eq:three}. All remaining sets have size at least
$t+2$ and at most one has size $t+2$, since $2(t+2)<s+t+1$. At most
$t+1$ vertices have been used before the first choice, and every
subsequent set has size at least $t+3$. In both cases \eqref{eq:used}
guarantees that the greedy procedure succeeds.

\parthead{Raising the degrees of the remaining connectors}
We have a tree $U$ in which the only possible violations of
\eqref{eq:T} on $V(U)$ occur at the $h-\ell$ connectors of degree two.
We apply Lemma~\ref{lem:insert} at each of them in turn, writing $U$ for
the current tree. Suppose $i$ connectors have been corrected and
$\ell+i<h$. By \eqref{eq:used},
\[
 r=|R_U|=s-t-1-\ell-i>0,
\]
where positivity follows from $t\le s-2$ for $h=1$ and
\eqref{eq:three} for $h=2$. Let $p\in B_a\setminus D$ be the next connector
and choose any $z\in R_U$. As $p$ is isolated in $G[S\setminus D]$,
$d_{R_U}(p)=0$.

Each neighbor of $z$ in $S$ contributes at most one to
$d_{R_U}(z)+b_U(z)$, and the vertices of $W$ contribute zero. Since $z\notin D$ and every vertex of $B_a\setminus D$ is isolated in $G[S\setminus D]$, all neighbors of $z$ in $B_a$ belong to $D$. Of these, at most $\ell$ are leaves and
the others have degree three, as previous corrections preserve the
degrees in $D$. If $z\notin B_a$, there are at most $s-t-2$ vertices
outside $B_a$ in $S\setminus\{z\}$. If $z\in B_a$, all its neighbors in $S$
belong to $D$. In either case
\[
 d_{R_U}(p)+d_{R_U}(z)+b_U(z)\le s-t-2+\ell<r+2,
\]
since $2\ell+i<3$ follows from $\ell+i<h\le2$. Lemma~\ref{lem:insert}
now raises the degree of $p$ to three. Repetition gives an admissible tree.

With four or more components we need only test four chosen marks
against $S$ at each merger. The exhaustive search over three marks and
a common neighbor is needed only once and takes $O(n^4)$ time. Selecting
the connectors, attaching leaves and making at most two corrections
take $O(n^2)$ time with an adjacency matrix. The bound follows from
Lemmas~\ref{lem:cover} and~\ref{lem:one}.
\end{proof}

\section{Extending an admissible tree}\label{sec:extend}

For an admissible tree $T$, put $R=R_T$, $r=|R|$, and let $L$ and $C$
be its sets of leaves and vertices of degree three, respectively. Then
\[
 S=R\mathbin{\dot\cup}L\mathbin{\dot\cup}C,\qquad |L|=|C|+2.
\]
In particular $r$ is even. For $z\in R$, write
\[
 B_z=N_G(z)\cap V(T),\qquad b_z=b_T(z)=d_L(z)-d_C(z).
\]
For a vertex set $X$, put $e(X)=|E(G[X])|$. For disjoint $X,Y$, let
$e(X,Y)$ denote the number of edges of $G$ between them.

The following lemma identifies the obstruction to adding two vertices
by a small number of edge changes. We keep track of these changes to
obtain a construction without having to find a largest admissible tree.

\begin{lemma}\label{lem:leaf}
Let $T$ be admissible with $r\ge2$. Suppose no admissible tree $T'$ on
$V(T)$ together with two vertices of $R$ satisfies $\mathcal{D}(T,T')\le6$.
Then each leaf of $T$ has at most one neighbor in $R$, and
\begin{equation}\label{eq:balance}
 b_z\ge r+1-d_R(z)\ge2\qquad(z\in R).
\end{equation}
In particular, every vertex of $R$ has a neighbor in $L$.
\end{lemma}

\begin{proof}
A leaf with two neighbors in $R$ would allow us to add both as leaves,
raising its degree from one to three. Thus $d_R(a)\le1$ for $a\in L$.

Suppose that $z\in R$ has no neighbor in $L$. Then $b_z\le0$. If some
leaf $a$ is adjacent to $y\in R$, then $y\ne z$ and
\[
 d_R(a)+d_R(z)+b_z\le1+(r-1)<r+2.
\]
Use Lemma~\ref{lem:insert} to add $z$ and raise the degree of $a$ to
two, then add $ay$. If there are no edges from $L$ to $R$, choose any
leaf $a$ and first add $z$ in the same way. In the resulting tree $U$,
choose $y\in R_U$. Now $d_{R_U}(a)=0$, $d_{R_U}(y)\le r-2$ and
$b_U(y)\le1$, since only the new leaf $z$ can contribute positively.
Thus Lemma~\ref{lem:insert} applies again at $a$. Both constructions
produce the forbidden tree with at most six edge changes.

Finally, for any $z\in R$ choose $y\in R\setminus\{z\}$ and a leaf $a$ adjacent
to $y$. If $1+d_R(z)+b_z<r+2$, we could again insert $z$ at $a$ and
then add $ay$. This proves \eqref{eq:balance}.
\end{proof}

\subsection{Two counts and a replacement}

Assume the hypotheses of Lemma~\ref{lem:leaf}. Set
\[
 L_0=\{a\in L:d_R(a)=0\},\qquad C_0=\{c\in C:d_R(c)=0\}.
\]
Since $e(L,R)=|L|-|L_0|$, we have
\begin{equation}\label{eq:neutral}
 |C_0|\ge |C|-e(C,R)=|L_0|-2+\sum_{z\in R}b_z.
\end{equation}
If $B_z$ is independent in the tree $T$, let $h_z$ count the edges
of $T$ with neither end in $B_z$. The edges incident with $B_z$ are
counted exactly once in the sum of the tree degrees on $B_z$. Hence
\begin{equation}\label{eq:miss}
 h_z=n-r-1-2|B_z|+b_z.
\end{equation}
For distinct $y,z\in R$ for which both neighborhoods are independent
in $T$, add the two identities \eqref{eq:miss}. Since $y,z\in S$, we may apply \eqref{eq:D}
even if they are adjacent. Substituting $|B_x|=d_G(x)-d_R(x)$ for
$x\in\{y,z\}$ gives
\begin{equation}\label{eq:pair}
 h_y+h_z\le b_y+b_z-2r-4+2d_R(y)+2d_R(z).
\end{equation}

If $c\in C$ and $N_T(c)\subseteq B_z$, we can \emph{replace} $c$ by $z$.
Delete $c$ and its three incident tree edges and join $z$ to the three
former neighbors of $c$. The new tree is isomorphic to $T$, remains
admissible and has the same leaf set. The replacement changes six edges.

\begin{lemma}\label{lem:outside}
Under the hypotheses of Lemma~\ref{lem:leaf}, if $e(R)>0$, there is an
admissible tree $T'$ of the same order with $\mathcal{D}(T,T')\le6$ and
$e(R_{T'})<e(R)$.
\end{lemma}

\begin{proof}
Take $yz\in E(G[R])$. If $B_z$ contains both ends of a tree edge,
subdivide that edge with $z$ and attach $y$ to $z$. This adds two
vertices and changes only four edges. Hence $B_z$ is independent in
$T$, and so is $B_y$ by symmetry. By \eqref{eq:pair},
\[
 h_y+h_z\le b_y+b_z+2r-8.
\]
On the other hand, \eqref{eq:neutral} and \eqref{eq:balance} give
\[
 |C_0|\ge b_y+b_z+2(r-2)-2\ge h_y+h_z+2.
\]
Relabel the pair so that $h_z\le h_y$. Then $|C_0|\ge2h_z+2$.
Every vertex of $C_0$ lies outside $B_z$. At most $2h_z$ of them
are incident with edges counted by $h_z$. Thus some $c\in C_0$ has
$N_T(c)\subseteq B_z$. Replace $c$ by $z$. As $c$ has no neighbor in
$R$, this reduces $e(R)$ by $d_R(z)>0$.
\end{proof}

\subsection{Two choices of the root}

When $R$ is independent, subdividing a tree edge with $z\in R$ no longer
allows us to attach another omitted vertex directly to $z$. We use two choices of a root to find an exchange in this case.

\begin{lemma}\label{lem:root}
Under the hypotheses of Lemma~\ref{lem:leaf}, if $R$ is independent in
$G$, then $B_z$ is independent in $T$ for every $z\in R$.
\end{lemma}

\begin{proof}
Suppose that an edge $e$ of $T$ has both ends in $B_z$. Choose
$y\in R\setminus\{z\}$ and put
\[
 Y=B_y,\quad Z=B_z,\quad M=Y\cap Z,\quad A=Y\setminus Z.
\]
Since $R$ is independent, \eqref{eq:D} gives
\begin{equation}\label{eq:large}
 |Y|+|Z|=d_G(y)+d_G(z)\ge n+1.
\end{equation}
By Lemma~\ref{lem:leaf}, $M$ contains no leaf of $T$. Subdivide $e$
with $z$ and root the resulting tree $U$ at $z$. Orient every edge
from parent to child.

\parthead{No edge is directed from $Y$ to $Z$ in $U$}
Suppose $p\to q$ were such an edge. Delete $pq$, join $q$ to $z$ and
attach $y$ at $p$. As $p\ne z$, the edge $zq$ was absent from $U$ and
reconnects the detached subtree. The degrees of $p,q$ are unchanged,
$z$ has degree three and $y$ is a leaf. The subdivision and this exchange
together change at most six edges of $T$, a contradiction.

This argument works for any edge of $T$ with both ends in $Z$. With
$y,z$ interchanged, subdividing any edge of $T$ with both ends in $Y$
by $y$ and rooting at $y$ forbids every edge directed from $Z$ to $Y$.

\parthead{At most one edge is directed from $M$ to $A$ in $U$}
Suppose that there are two such edges $e_i=p_iq_i$ directed from $p_i$
to $q_i$ for $i=1,2$. Both are edges of $T$, since neither is incident
with $z$. Number them so that $p_1$ is no farther from $z$ than $p_2$.
Then $e_1$ lies in the component of $U-e_2$ containing $p_2$. Otherwise
$p_1$ would lie in the subtree rooted at $q_2$, farther from $z$ than
$p_2$. Suppressing $z$ and restoring $e$ preserves this relation in
$T-e_2$.

Both ends of $e_1$ belong to $Y$. Subdivide $e_1$ in the original tree
$T$ with $y$ and root at $y$. The edge $e_2$ is still directed from
$p_2$ to $q_2$. Since $p_2\in M\subseteq Z$ and $q_2\in A\subseteq Y$,
this contradicts the prohibition on edges directed from $Z$ to $Y$ after rooting at $y$.

\parthead{Counting children}
Each vertex of $M$ has at least one child in $U$, since it is neither
the root nor a leaf. Distinct parents have disjoint sets of children.
None of these children belongs to $Z$ and at most one belongs to $A$.
Thus at least $|M|-1$ of them belong to $V(T)\setminus(Y\cup Z)$. Now
\eqref{eq:large} yields
\[
 n-r=|V(T)|\ge |Y\cup Z|+|M|-1=|Y|+|Z|-1\ge n,
\]
which is impossible.
\end{proof}

\subsection{Replacing two vertices simultaneously}

\begin{proposition}\label{prop:improve}
For every nonspanning admissible tree $T$ there is an admissible tree
$T'$ with $\mathcal{D}(T,T')\le14$ for which one of the following holds.
\begin{enumerate}
\item[\rm (i)] $|V(T')|=|V(T)|+2$.
\item[\rm (ii)] $|V(T')|=|V(T)|$ and $e(R_{T'})<e(R_T)$.
\end{enumerate}
\end{proposition}

\begin{proof}
Suppose neither conclusion holds within the stated bound. Then $r\ge2$.
Lemma~\ref{lem:leaf} applies to $T$ and to any admissible tree $U$
obtained by one replacement. Indeed, $\mathcal{D}(T,U)\le6$, so a two-vertex
extension of $U$ changing at most six edges would give (i) with at most
twelve changes in total.

Apply Lemma~\ref{lem:outside} to $T$. Since (ii) is excluded, $R$ is
independent in $G$. By Lemma~\ref{lem:root}, every $B_z$ is independent
in $T$. Summing \eqref{eq:pair} over all unordered pairs in $R$ and
dividing by $r-1$ now gives
\begin{equation}\label{eq:sum}
 \sum_{z\in R}h_z\le\sum_{z\in R} b_z-r(r+2).
\end{equation}
Consider the vertices of $C_0$ that can be replaced by \emph{any}
omitted vertex, and denote their set by
\[
 P=\{c\in C_0:N_T(c)\subseteq B_z\text{ for every }z\in R\}.
\]
For each $c\in C_0\setminus P$, choose a tree edge $cu$ with $u\notin B_z$
for some $z\in R$. As $c$ lies outside every $B_z$, this edge is counted
by $h_z$. If an edge is chosen by both its ends, both ends are in $C_0$,
so it is counted by all $r\ge2$ terms. Consequently
\[
 |C_0\setminus P|\le\sum_{z\in R} h_z.
\]
Combining this with \eqref{eq:neutral} and \eqref{eq:sum} gives
\begin{equation}\label{eq:more}
 |P|\ge |L_0|-2+\sum_{z\in R}(b_z-h_z)
       \ge |L_0|-2+r(r+2)>|L_0|.
\end{equation}

For each $c\in P$, put $F_c=N_G(c)\cap L$. Replace $c$ by any $z\in R$
in $T$. The new tree has leaf set $L$ and omits $c$, so
Lemma~\ref{lem:leaf} gives $F_c\ne\varnothing$. For each $y\in R$,
we can choose the replacement $z$ different from $y$. The new tree then
omits both $c$ and $y$, which cannot have a common neighbor in $L$ by
the same lemma. As $y$ was arbitrary, $F_c\subseteq L_0$.

Finally let $c,d$ be distinct vertices of $P$. They cannot be adjacent
in $T$, since otherwise $d$ would belong to every $B_z$ despite
$d\in C_0$. Choose distinct $y,z\in R$ and simultaneously replace $c,d$
by $y,z$, respectively. No tree edge joins the two replaced vertices,
so all required edges exist by the definition of $P$. The result is
isomorphic to $T$, has the same leaves, and differs from $T$ in at most
twelve edges. If $a\in F_c\cap F_d$, then attaching the two omitted
vertices $c,d$ at the leaf $a$ gives (i) with at most fourteen changes.
Thus the $F_c$ are pairwise disjoint nonempty subsets of $L_0$, contrary
to \eqref{eq:more}.
\end{proof}

\section{Completion of the proof and sharpness}\label{sec:end}

\begin{proof}[Proof of Theorems~\ref{thm:sum} and~\ref{thm:main}]
Start with an admissible tree given by Proposition~\ref{prop:start}.
Apply Proposition~\ref{prop:improve} until the tree spans $G$. The pair
$(|R_T|,e(R_T))$ decreases lexicographically at each step. The resulting
tree satisfies \eqref{eq:T}.

We detail how to find an improvement in $O(n^2)$ time, using an adjacency
matrix for $G$ and adjacency lists for the current tree.

\parthead{Finding an improvement}
Compute the sets $B_z$ and the counts in Lemma~\ref{lem:leaf}. If a
leaf has two omitted neighbors, an omitted vertex has no leaf neighbor,
or \eqref{eq:balance} fails, the proof of that lemma gives an immediate
extension. Each use of Lemma~\ref{lem:insert} requires just one scan of
a rooted tree. Otherwise the conclusions of Lemma~\ref{lem:leaf} hold.

If $G[R]$ has an edge, choose one and test its two ends as in
Lemma~\ref{lem:outside}. The test gives either an extension by subdivision
or a single replacement. If $R$ is independent, scan the tree edges for
each $B_z$. When a tree edge has both ends in some $B_z$, choose any
other omitted vertex $y$ and follow Lemma~\ref{lem:root}. The first
rooting either gives an extension or yields at least two edges from
$M$ to $A$ by the count of children. In the latter case the second
rooting gives the extension.

It remains to handle the case in which all $B_z$ are independent in $T$.
Compute $P$ using $\bigcap_{z\in R} B_z$, and scan the pairs in
$P\times L$ to form the sets $F_c$. By \eqref{eq:more}, some $F_c$ is
empty, meets $L\setminus L_0$, or intersects another $F_d$. As in the proof of
Proposition~\ref{prop:improve}, one or two replacements then expose an
omitted vertex with no leaf neighbor or a leaf with two omitted neighbors.
The first step of this procedure now gives an extension. Testing membership
and recording the first set containing each leaf take constant time per
pair, so the entire improvement takes $O(n^2)$ time.

\parthead{Number of improvements}
There are at most $n/2$ extensions. Each omits at most two previously
covered vertices because it uses at most two replacements before adding
two vertices. It can therefore increase $e(R_T)$ by at most $2n$.
Since initially $e(R_T)\le\binom n2$ and each step of type (ii)
decreases it by at least one, there are $O(n^2)$ steps in total.
Including the initial construction, the running time is $O(n^4)$.
This proves Theorem~\ref{thm:sum}. Theorem~\ref{thm:main} follows since
its minimum degree hypothesis implies \eqref{eq:D}.
\end{proof}

\subsection{Sharpness}
The minimum degree threshold cannot be lowered by one, even if we fix
the size of the prescribed set and allow arbitrary degrees of the required
parities.

\begin{proposition}\label{prop:sharp}
For every $n\ge3$ and every even $s$ with $2\le s<n$, there exist an
$n$-vertex graph $G$ of minimum degree $\lfloor n/2\rfloor$ and an
$s$-element set $S\subseteq V(G)$ such that no spanning tree $T$ of $G$
has $O(T)=S$.
\end{proposition}

\begin{proof}
Take $G=K_{\lfloor n/2\rfloor,\lceil n/2\rceil}$ with parts $A,B$.
Every spanning tree $T$ satisfies
\[
 |O(T)\cap A|\equiv\sum_{v\in A}d_T(v)=n-1\pmod 2,
\]
since each edge is counted once. The possible values of $|S\cap A|$
form the integer interval from $\max\{0,s-|B|\}$ to $\min\{s,|A|\}$.
It contains two consecutive integers because $0<s<n$ and both parts
are nonempty. Choose $S$ with $|S\cap A|$ of parity opposite to $n-1$.
\end{proof}

When $4$ divides $n$, the same example also works for $S=V(G)$, as
observed by Zheng and Wu~\cite{ZW}.

\subsection{A degree-sum question}
For $n\ge3$, the only step that needs \eqref{eq:D} on an adjacent pair
is the application of \eqref{eq:pair} in Lemma~\ref{lem:outside}. In
particular, if $S$ is independent, the ordinary degree-sum condition for
Hamilton-connectedness already suffices. It is natural to ask whether
the same holds for arbitrary $S$.

\begin{question}
Let $G$ have order $n\ge2$ and suppose that $d_G(x)+d_G(y)\ge n+1$
for every pair of distinct nonadjacent vertices $x,y$. Does $G$ have
a spanning tree satisfying \eqref{eq:T} for every nonempty even set
$S\subseteq V(G)$?
\end{question}

\noindent {\bf Declaration of generative AI use}

\vspace{2mm} The authors used ChatGPT (OpenAI) to assist in developing the mathematical arguments and in drafting and editing the manuscript. The authors are responsible for the content of the manuscript.

\end{document}